\documentclass[12pt]{amsart}
\usepackage{amsmath,amssymb,amsthm}
\usepackage[margin=1.12in]{geometry}
\usepackage[hidelinks]{hyperref}
\allowdisplaybreaks[4]

\newtheorem{theorem}{Theorem}
\newtheorem{lemma}{Lemma}

\theoremstyle{remark}

\newcommand{\C}{\mathbb C}
\newcommand{\R}{\mathbb R}
\newcommand{\Z}{\mathbb Z}
\newcommand{\Nzero}{\mathbb Z_{\geq 0}}
\newcommand{\Rea}{\operatorname{Re}}
\newcommand{\Ima}{\operatorname{Im}}

\newcommand{\Hess}{D_{\R}^{2}}
\newcommand{\abs}[1]{\lvert#1\rvert}

\title[Three spheres without CR umbilics]{Three Spheres without CR Umbilics}

\author[Z. Wang]{Zhiwei Wang}
\address{Zhiwei Wang: Laboratory of Mathematics and Complex Systems (Ministry of Education)\\ School of Mathematical Sciences\\ Beijing Normal University\\ Beijing 100875\\ P. R. China}
\email{zhiwei@bnu.edu.cn}

\author[C. Yue]{Chenlong Yue}
\address{Chenlong Yue: School of Mathematical Sciences\\ Beijing Normal University\\ Beijing 100875\\ P. R. China}
\email{aystl271828@163.com}

\begin{document}
	\begin{abstract}
		We construct bounded strongly convex domains in $\C^2$ whose real algebraic boundaries have no CR umbilical points. Their closures are diffeomorphic to the closed ball, and their boundaries may be chosen arbitrarily close to the standard sphere in the $C^\infty$ topology. This answers a longstanding question proposed by Chern and Moser \cite{CM} in 1974.
		
	\end{abstract}
	\maketitle
	
	In classical surface theory, a surface in $\R^3$ osculates a sphere to higher order at an umbilical point than at a generic point. The Carath\'eodory conjecture asserts that every smooth closed convex surface in $\R^3$ has at least two umbilical points, a famous result  established in the real-analytic case (see, e.g., \cite{Ham,Bol,Klo}.). In CR geometry, a point on a strictly pseudoconvex hypersurface in $\C^2$ is called \emph{CR umbilical} if Cartan's sixth-order invariant vanishes there \cite{CM}, which means that the hypersurface osculates the unit sphere $S^3$ to higher order at that point. A longstanding question going back to Chern and Moser \cite[p.~247]{CM} asks: \emph{Are there compact manifolds(embedded in $\mathbb{C}^2$) without umbilical points? Are there such manifolds diffeomorphic to the sphere $S^3$?} 
	
	Ebenfelt-Son-Zaitsev \cite{ESZ} resolved the first part of the Chern-Moser question by constructing compact strictly pseudoconvex hypersurfaces without CR umbilics having the topology of a three-torus, and asked \emph{whether a spherical example without CR umbilical points exists} (more precisely, a bounded strictly pseudoconvex domain whose closure is diffeomorphic to the closed ball)? Webster \cite{Web} showed that a generic real ellipsoid
	in $\C^n$, $n\geq 3$, has no CR umbilical points,
	Huang and Ji \cite{HJ} proved that every real ellipsoid
	in $\C^2$ has at least four CR umbilical points, in analogy with the Carath\'eodory conjecture, they asked \emph{whether every compact strongly convex hypersurface in $\C^2$ must have at least two CR umbilical points}?
	
	Recent counterexamples to the Carath\'eodory
	conjectures were announced by Levent Alp\"oge.
	Subsequently, Ando and Umehara \cite{AU} gave a simpler,
	self-contained construction based on trigonometric seed functions.
	Their construction motivated the approach developed in this paper.
	They use trigonometric seed functions to construct a strictly convex, closed $C^\infty$ surface in $\R^3$ with a unique umbilical point, obtained as an arbitrarily small smooth perturbation of the standard unit two-sphere. Since $S^2$ admits no nowhere-vanishing smooth line field, every embedded $2$-sphere in $\R^3$ must have at least one umbilical point. In contrast, the CR bundle $T^{1,0}S^3$ is trivial, so there is no topological obstruction to the absence of CR umbilical points on $S^3$. This inspired us to seek hypersurfaces without CR umbilical points as small perturbations of the standard unit three-sphere.
	
	The main result of this paper answers both the questions of Chern-Moser, Huang-Ji and Ebenfelt-Son-Zaitsev.
	
	\begin{theorem}\label{thm:main}
		There exist bounded strongly convex domains in $\C^2$, with closures diffeomorphic to the closed ball, whose smooth real algebraic boundaries have no CR umbilical points. Moreover, these boundaries can be chosen arbitrarily close to the unit sphere $S^3$ in the $C^\infty$ topology.
	\end{theorem}
	
	\noindent\textbf{Strategy.}
	Let $\rho_0=\abs{z}^2+\abs{w}^2-1$ be the  defining function of $S^3\subset \C^2$. We seek a candidate in the family $\rho_\epsilon:=\rho_0+\epsilon P$ for a suitable real polynomial $P$. By a result of Ebenfelt-Zaitsev \cite{EZ}, the CR umbilical locus of $M_\epsilon:=\{\rho_\epsilon=0\}$ is the zero locus of an invariant $Q(\rho_\epsilon)$ which can be viewed as higher order analogs of Fefferman’s operator(see \S\ref{sec:cartan}). In Lemma~\ref{lem:linear}, we compute the first variation of $Q(\rho_\epsilon)$ at $\rho_0$: its constant term vanishes, the leading term is of order $\epsilon$, and the remainder is $O(\epsilon^2)$. To ensure that $M_\epsilon$ has no CR umbilical points for small $\epsilon>0$, it suffices to choose $P$ so that the coefficient of $\epsilon$ is nowhere vanishing on $S^3$.

	The paper is organized as follows.
	In \S\ref{sec:cartan}, we recall the determinantal expression for the Cartan invariant and compute its first variation at the standard sphere. In \S\ref{sec:criterion}, we reduce the construction to a nonvanishing condition expressed in terms of vector fields on $S^2$. In \S\ref{sec:examples}, we construct explicit polynomial examples and complete the proof of Theorem~\ref{thm:main}.

	\subsection*{Acknowledgements}
	This research is supported by the National Key R\&D Program of China
	(Grant Nos.~2021YFA1002600). Z.~Wang is partially supported by grants from the National Natural Science Foundation of China (NSFC) (Nos.~12571085, and  by the Fundamental Research Funds for the
	Central Universities. 
	
	\vspace{0.5em}
	\noindent\textbf{AI Disclosure.}
	ChatGPT was used under our direction to assist in searching for the trigonometric seed function $F(x,y)$ discussed in Lemma 4, and 
	we have formalized in Lean~4 the existence of a polynomial
	$\rho\in\mathbb{Z}[x_1,x_2,x_3,x_4]$ such that
	$D_{\mathbb{R}}^2 \rho\ge 2I$ on $\mathbb{R}^4$ and
	$Q(\rho)$ is nowhere zero on $\{\rho=0\}$.
	The Lean source files are available at
	\par\noindent
	{\footnotesize\url{https://github.com/steinlong/Mathematics/tree/3ffc87a/lean/CR-Umbilics}.\par}
	
	\section{The Cartan invariant}
	\label{sec:cartan}
	In the standard Euclidean coordinates $(z,w)$ on $\mathbb{C}^2$, assume $\rho(z,w)$ is real-valued smooth  function, on the domain where $\rho$ is defined, let
	\[
	L_\rho=-\frac{\partial\rho}{\partial w}\partial_z+\frac{\partial\rho}{\partial z}\partial_w,\quad
	K_\rho=\overline{L_\rho},
	\]
	and
	\[
	J_\rho=\left(\frac{\partial\rho}{\partial w}\right)^2\rho_{zz}
	-2\frac{\partial\rho}{\partial z}\frac{\partial\rho}{\partial w}\rho_{zw}
	+\left(\frac{\partial\rho}{\partial z}\right)^2\rho_{ww},
	\]
	where double subscripts denote second-order partial derivatives, namely $\rho_{zz}=\frac{\partial^2\rho}{\partial z^2}$, $\rho_{zw}=\frac{\partial^2\rho}{\partial z\partial w}$, and $\rho_{ww}=\frac{\partial^2\rho}{\partial w^2}$, throughout the paper, we reserve this shorthand notation exclusively for entries of the Hessian, and we denote the real Hessian matrix of \(\rho\) by \(D_{\mathbb{R}}^2 \rho\). Following Ebenfelt and Zaitsev \cite{EZ}, define the polynomial in the $6$-jet of $\rho$ by
	\begin{equation}\label{eq:Q}
		Q(\rho)=\det\bigl(K_\rho^k U_j\bigr)_{0\leq j,k\leq 4},
	\end{equation}
	where $U_j=\left(\frac{\partial\rho}{\partial z}\right)^j\left(\frac{\partial\rho}{\partial w}\right)^{3-j}$ for $0\le j\le 3$ and $U_4=J_\rho$.
	
	\begin{theorem}[{Ebenfelt--Zaitsev, \cite[Proposition 4.1]{EZ}}]\label{thm:EZ}
		Let $M=\{\rho=0\}\subset\C^2$ be a smooth Levi-nondegenerate hypersurface, the CR umbilical locus of $M$ is the zero locus of $Q(\rho)$ on $M$.
	\end{theorem}
	
	Although $Q(\rho)$ itself depends on the coordinates and the choice of defining function, the condition $Q(\rho)=0$ on $M$ is independent of these choices and invariant under local CR equivalences.
	
	For $\xi=(z,w)$, write $\abs\xi^2=\abs z^2+\abs w^2$. When $M$ is the unit sphere, we introduce some special notation:
	\[
	\rho_0=\abs \xi^2-1,\quad
	L_3:=L_{\rho_0}=-\bar w\partial_z+\bar z\partial_w,\quad
	K_3:=K_{\rho_0}=-w\partial_{\bar z}+z\partial_{\bar w}.
	\]
	
	\begin{lemma}\label{lem:linear}
		Let $U\subset\C^2$ be an open neighborhood of $S^3$, and let $P\in C^\infty(U,\R)$. Then
		\begin{equation}\label{eq:linear}
			Q(\rho_0+\epsilon P)(\xi)
			=12\epsilon\abs\xi^{12}K_3^4L_3^2P(\xi)+O(\epsilon^2)
		\end{equation}
		for $\xi\in U$, uniformly on each compact subset of $U$.
	\end{lemma}
	\begin{proof}
		The linearization of $Q$ at $\rho_0$ is due to Ebenfelt and Zaitsev \cite[Proposition 6.1]{EZ},  we yields the exact leading factor $12\abs\xi^{12}$ in \eqref{eq:linear}. Set $\rho_\epsilon=\rho_0+\epsilon P$, then $\frac{\partial\rho_\epsilon}{\partial z}=\bar z+\epsilon\frac{\partial P}{\partial z}$,  $\frac{\partial\rho_\epsilon}{\partial w}=\bar w+\epsilon\frac{\partial P}{\partial w}$ ,
		$L_{\rho_\epsilon}=L_3+\epsilon L_P$, and $K_{\rho_\epsilon}=K_3+\epsilon K_P$.
		
		Let $D_\epsilon=\bigl(K_{\rho_\epsilon}^k U_j(\rho_\epsilon)\bigr)_{0\le j,k\le 4}$. For $0\le j\le 3$, we have $U_j(\rho_\epsilon)=\bar w^{3-j}\bar z^j+O(\epsilon)$. Applying $(K_3+\epsilon K_P)^4$ to $U_{j}(\rho_{\epsilon})$,  we have $K_3^4(\bar w^{3-j}\bar z^j)=0$ by noticing that $K_3$ lowers the degree in $(\bar z,\bar w)$ by one. Thus we have  $K_{\rho_\epsilon}^4 U_j(\rho_{\epsilon})=O(\epsilon)$.
		Since $(\rho_0)_{zz}=(\rho_0)_{zw}=(\rho_0)_{ww}\equiv 0$, we have
		\begin{align*}
			J_{\rho_\epsilon}
			&=\epsilon\left(\left(\frac{\partial\rho_\epsilon}{\partial w}\right)^2 P_{zz}
			-2\frac{\partial\rho_\epsilon}{\partial z}\frac{\partial\rho_\epsilon}{\partial w} P_{zw}
			+\left(\frac{\partial\rho_\epsilon}{\partial z}\right)^2 P_{ww}\right)\\
			&=\epsilon\bigl(\bar w^2 P_{zz}-2\bar z\bar w P_{zw}+\bar z^2 P_{ww}\bigr)+O(\epsilon^2)\\
			&=\epsilon L_3^2 P+O(\epsilon^2).
		\end{align*}
		When $(K_3+\epsilon K_P)^k$ is applied to $J_{\rho_\epsilon}$, every term involving $K_P$ carries at least one factor of $\epsilon$ and can therefore be absorbed into the quadratic remainder, thus we obtain
		\[
		K_{\rho_\epsilon}^k J_{\rho_\epsilon}=\epsilon K_3^k L_3^2 P+O(\epsilon^2),\quad 0\le k\le 4.
		\]
		Combining this with the expansion of $U_j(\rho_\epsilon)$, we can write $D_\epsilon$ in $(4+1)\times(4+1)$ block form:
		\[
		D_\epsilon=
		\begin{pmatrix}
			B+O(\epsilon) & O(\epsilon)\\
			O(\epsilon) & \epsilon K_3^4 L_3^2 P+O(\epsilon^2)
		\end{pmatrix},
		\quad
		B=\bigl(K_3^k(\bar w^{3-j}\bar z^j)\bigr)_{0\le j,k\le 3}.
		\]
		Expanding $\det D_\epsilon$ along the last row, the bottom right entry contributes $\epsilon(\det B)\,K_3^4 L_3^2 P+O(\epsilon^2)$, whereas each remaining entry is $O(\epsilon)$ and multiplies a $4\times 4$ minor whose last column is $O(\epsilon)$. Hence
		\[
		Q(\rho_0+\epsilon P)=\det D_\epsilon=\epsilon(\det B)\,K_3^4 L_3^2 P+O(\epsilon^2).
		\]
		
		Only the $\det (B)$ is still to be determined, which calls for a certain trick, a device that will be used in Lemma ~\ref{lem:equator}. Note that $K_3 z=K_3 w=0$ and $K_3(\abs\xi^2)=z(-w)+wz=0$. Multiplying row $j$ of $B$ by $z^j$ ($0\le j\le 3$) and substituting $z\bar z=\abs\xi^2-w\bar w$ gives
		\[
		z^6\det B=\det\Bigl(K_3^k\bigl(\bar w^{3-j}(\abs\xi^2-w\bar w)^j\bigr)\Bigr)_{0\le j,k\le 3}.
		\]
		Expanding $(|\xi|^2 - w\bar{w})^j$ by the binomial theorem, and treating all terms annihilated by $K_3$ as constants,
		\[
		K_3^k\Bigl(\bar w^{3-j}(\abs\xi^2-w\bar w)^j \Bigl)
		=\sum_{i=0}^{j}\binom{j}{i}(-w)^{j-i}\abs\xi^{2i}\,K_3^k(\bar w^{3-i}).
		\]
		Define the lower-triangular $4\times 4$ matrix $L=(L_{ji})_{0\le j,i\le 3}$ by $L_{ji}=\binom{j}{i}(-w)^{j-i}\abs\xi^{2i}$ for $i\le j$ and $L_{ji}=0$ for $i>j$. We can express the target matrix as the product of two matrices with easily computed determinants.
		\[
		\Bigl(K_3^k\bigl(\bar w^{3-j}(\abs\xi^2-w\bar w)^j\bigr)\Bigr)_{0\le j,k\le 3}
		=L\cdot\bigl(K_3^k(\bar w^{3-i})\bigr)_{0\le i,k\le 3}.
		\]
		The diagonal entries of $L$ are $1,\abs\xi^2,\abs\xi^4,\abs\xi^6$, so $\det L=\abs\xi^{12}$. The second matrix is
		\[
		\begin{pmatrix}
			\bar w^3 & 3z\bar w^2 & 6z^2\bar w & 6z^3\\
			\bar w^2 & 2z\bar w   & 2z^2       & 0\\
			\bar w   & z          & 0          & 0\\
			1        & 0          & 0          & 0
		\end{pmatrix},
		\]
		whose determinant is $12z^6$. Hence $z^6\det B=12z^6\abs\xi^{12}$. Dividing by $z^6$ for $z\ne 0$ and extending by continuity yields $\det B=12\abs\xi^{12}$, which proves \eqref{eq:linear}.
	\end{proof}
	
	\section{A criterion on the two-sphere}
	\label{sec:criterion}
	Let us recall the standard Hopf fibration $(z,w)\mapsto(2\Rea(z\bar w),2\Ima(z\bar w),\abs z^2-\abs w^2)$. One way to simplify the construction of $P$ is to use the Hopf fibration to reduce the problem to the two-sphere. The resulting polynomial $P$ will also possess a certain $U(1)$ symmetry. Ebenfelt and Son \cite[Theorem 1.3]{ES} proved that a compact strictly pseudoconvex CR three manifold admitting a free, everywhere transverse CR $U(1)$ action has an orbit consisting entirely of CR umbilical points whenever the quotient surface $M/U(1)$ is not a torus. In order to avoid CR transversality of the $U(1)$-action,
	consider the following map
	\begin{equation}\label{eq:hopf}
		\pi:S^3\longrightarrow S^2,\quad
		\pi(z,w)=(2\Rea(zw),2\Ima(zw),\abs z^2-\abs w^2).
	\end{equation}
	The identity $4\abs{zw}^2+(\abs z^2-\abs w^2)^2=(\abs z^2+\abs w^2)^2$ confirms that $\pi(S^3)\subset S^2$. Its fibers are the orbits of the free circle action
	\begin{equation}\label{eq:action}
		(z,w)\longmapsto(e^{it}z,e^{-it}w).
	\end{equation}Composing with $(z,w)\mapsto(z,\bar w)$ identifies $\pi$ with the standard Hopf fibration. 
	
	On $\R^3$ with coordinates $(X,Y,Z)$, set
	\[A=Z\partial_X-X\partial_Z,\quad B=Z\partial_Y-Y\partial_Z,\quad
	C=X\partial_Y-Y\partial_X,\]
	\begin{equation}\label{eq:fields}
		L=A-iB ,\quad K=A+iB ,\quad T=K^4L^2.
	\end{equation}
	On $S^2$, the fields $A,B,C$ form a basis of the Lie algebra $\mathfrak{so}(3)$ of infinitesimal rotations, and $K,L$ are the corresponding complex combinations in $\mathfrak{so}(3,\C)$.
	
	\begin{lemma}\label{lem:intertwine}
		For every smooth function $\varphi$ defined near $S^2$ and all $p,q\in\Nzero$, then
		\[
		\pi^*\Bigl(K^p L^q\varphi\Bigl)=K_3^p L_3^q(\pi^*(\varphi)) \quad\text{on }S^3
		\]
	\end{lemma}
	\begin{proof}
		Set $u=zw$ and $v=\abs z^2-\abs w^2$. Acting on smooth functions of $u,\bar u,v$, the fields $L_3$ and $K_3$ take the form
		\begin{equation}\label{eq:uv}
			L_3=v\partial_u-2\bar u\partial_v,\quad
			K_3=v\partial_{\bar u}-2u\partial_v.
		\end{equation}
		Since $X+iY=2u$ and $Z=v$, by a change of coordinate frames, one readily verifies that the pullback commutes with the vector fields $L$ and $K$, i.e. $\pi^*\Bigl(L\varphi\Bigl)=L_3(\pi^*(\varphi))$ and $\pi^*\Bigl(K\varphi\Bigl)=K_3(\pi^*(\varphi))$, and the general $(p,q)$ identity follows by induction.
	\end{proof}
	
	\begin{theorem}\label{thm:criterion}
		Suppose that a real polynomial $\varphi\in\R[X,Y,Z]$ satisfies
		\begin{equation}\label{eq:criterion}
			K^4 L^2\varphi\ne 0\quad\text{everywhere on }S^2.
		\end{equation}
		Then for all sufficiently small $\epsilon>0$, there exists a family of bounded strongly convex domains $\Omega_\epsilon\subset\C^2$ with smooth real algebraic boundaries without CR umbilics. As $\epsilon\to 0$, the boundaries converge to $S^3$ in $C^\infty$, each closure $\overline\Omega_\epsilon$ is diffeomorphic to the closed ball, and each $\Omega_\epsilon$ is invariant under \eqref{eq:action}.
	\end{theorem}
	\begin{proof}
		The pullback of $\varphi$ to $S^3$  through the map $\pi: S^3\rightarrow S^2$ is again a polynomial, which we denote by $P$, its real Hessian $\Hess P$ grows at most polynomially on $\R^4$. By Lemma~\ref{lem:intertwine} and \eqref{eq:criterion}, we have $\mu:=\min_{S^3}\abs{TP}>0$. Noticing that
		\[
		\Hess(1+\abs\xi^2)^m \ge 2m(1+\abs\xi^2)^{m-1}I,
		\]
		we can choose sufficient large integers $m,c>0$ such that $B_P(\xi):=P(\xi)+c(1+\abs\xi^2)^m$ is convex on $\R^4$. Both $K_3$ and $L_3$ annihilate radial functions, so $TB_P=TP$.
		
		For $\epsilon>0$, define
		\begin{equation}\label{eq:defining}
			S_\epsilon(\xi)=\abs\xi^2-1+\epsilon B_P(\xi),\quad
			\Omega_\epsilon=\{S_\epsilon<0\}.
		\end{equation}
		There exists $\epsilon_0>0$ such that, for every $0<\epsilon\leq\epsilon_0$, we have $S_\epsilon(0)<0$ and $\Hess S_\epsilon\ge 2I$ on $\R^4$. By uniform strongly convexity of $S_{\epsilon}$, its zero level set $M_\epsilon:=\{S_\epsilon=0\}$ is compact and smooth, and bounds a nonempty bounded strongly convex domain $\Omega_\epsilon$. Strongly convexity ensures each ray from the origin meets $M_\epsilon$ in a unique point. 
		
		We now show that $\Omega_\epsilon$ is diffeomorphic to $\mathbb{B}^2$, since convex domains are contractible about original point, the radial distance is uniquely determined in each direction. Regarding the radial distance as an unknown function, the implicit function theorem and compactness of $S^3$ yield a smooth radial parametrization $\xi=r_\epsilon(p)p$ ($p\in S^3$) of $M_\epsilon$ with $r_\epsilon(p)=1+O(\epsilon)$. Thus $M_\epsilon\to S^3$ in $C^\infty$ as $\epsilon\to 0$. Choosing a smooth cutoff $\eta\in C^\infty([0,1])$ vanishing near $0$ and equal to $1$ near $1$, the radial map
		\[
		rp\longmapsto r\bigl(1+\eta(r)(r_\epsilon(p)-1)\bigr)p,\quad 0\le r\le 1,\ p\in S^3,
		\]
		giving a diffeomorphism from $\mathbb{B}^2$ onto $\overline\Omega_\epsilon$.
		
		Because the expansion in Lemma~\ref{lem:linear} holds uniformly on a fixed compact neighborhood of $S^3$ (where $Q(\rho_0)\equiv 0$), evaluating at $\xi=r_\epsilon(p)p$ with $r_\epsilon(p)=1+O(\epsilon)$ and using the smoothness of $\abs\xi^{12}TB_P$ yields
		\begin{equation}\label{eq:moving}
			Q(S_\epsilon)(r_\epsilon(p)p)=12\epsilon\, TP(p)+O(\epsilon^2),\quad p\in S^3,
		\end{equation}
		uniformly in $p$. Taking $\epsilon>0$ small enough we see that $Q(S_\epsilon)$ never vanishes on $M_\epsilon$, so $M_\epsilon$ has no CR umbilical points by Theorem~\ref{thm:EZ}. The invariance of $\Omega_\epsilon$ under \eqref{eq:action} follows directly from the invariance of $\pi$ and $\abs\xi^2$.
	\end{proof}
	
	\section{Examples of strongly convex three spheres}
	\label{sec:examples}
	In this section, writing $(x,y,z)$ for the coordinates $(X,Y,Z)$ on $\mathbb{R}^3$, we will construct explicit real polynomials $\varphi\in\R[x,y,z]$ with rational coefficients satisfying the criterion \eqref{eq:criterion} on $S^2=\{x^2+y^2+z^2=1\}$ .
	Set $\zeta=x+iy$, the vector fields $L$ and $K$ in \eqref{eq:fields} take the form
	\begin{equation}\label{eq:LK_zeta}
		L=2z\partial_\zeta-\bar\zeta\partial_z,\quad
		K=2z\partial_{\bar\zeta}-\zeta\partial_z.
	\end{equation}
	Both $L$ and $K$ annihilate $\zeta\bar\zeta+z^2$ and are therefore tangent to $S^2$.
	\begin{lemma}\label{lem:equator}
		The polynomial
		\begin{equation}\label{eq:phi0}
			\varphi_0(x,y,z)=-xy(1+z^2)^2
		\end{equation}
		satisfies $K^4 L^2\varphi_0=144i$ on the equator $\{z=0\}\subset S^2$.
	\end{lemma}
	\begin{proof}
		Since $\zeta^2-\bar\zeta^2=4ixy$, we have $\varphi_0=\frac{i}{4}(\zeta^2-\bar\zeta^2)(1+z^2)^2$. Applying \eqref{eq:LK_zeta} and substituting $\zeta\bar\zeta=1-z^2$ on $S^2$ yields
		\begin{align*}
			L\bigl(\zeta^2(1+z^2)^2\bigr)
			&=4z\zeta(1+z^2)^2-4z\zeta^2\bar\zeta(1+z^2)\\
			&=4z\zeta(1+z^2)\bigl((1+z^2)-(1-z^2)\bigr)\\
			&=8\zeta(z^3+z^5)\quad\text{on }S^2.
		\end{align*}
		Applying $L$ once more on $S^2$ gives
		\[
		L^2\bigl(\zeta^2(1+z^2)^2\bigr)
		=16z(z^3+z^5)-8(1-z^2)(3z^2+5z^4)
		=56z^6-24z^2\quad\text{on }S^2.
		\]
		For the conjugate term, $L\bar\zeta=0$ and $Lz=-\bar\zeta$ give
		\[
		L\bigl(\bar\zeta^2(1+z^2)^2\bigr)=-4z\bar\zeta^3(1+z^2),\quad
		L^2\bigl(\bar\zeta^2(1+z^2)^2\bigr)=4\bar\zeta^4(1+3z^2).
		\]
		
		Because $K$ is also tangent to $S^2$, we may apply $K^4$ directly to these restrictions. From $K\zeta=0$, and $Kz=-\zeta$, we obtain $K^4z^k =24\delta_4^k\zeta^4$ on  $\{z=0\}$, we  immediately deduce   $$K^4 L^2\bigl(\zeta^2(1+z^2)^2\bigr)=K^4 L^2\bigl(56z^6-24z^2\bigr)=0,$$
		following the same trick as in the proof of Lemma~\ref{lem:linear}, multiplying $\zeta^4$ we have
		\[\zeta^4K^4L^2\bigl( \bar\zeta^2(1+z^2)^2\bigr)=\zeta^4K^4(4\bar\zeta^4+12\bar\zeta^4z^2)=K^4\bigl(4(1-z^2)^4+12(1-z^2)^4z^2\bigl)=-576 \zeta^4.\]
		Finally $K^4 L^2\varphi_0=\frac{i}{4}\bigl(0-(-576)\bigr)=144i$ on $\{z=0\}$.
	\end{proof}
	AI suggested using the following function as a seed for the construction of periodic perturbations.
	\begin{lemma}\label{lem:seed}
		With $\zeta=x+iy$, define a periodic function on $\R^2$
		\begin{equation}\label{eq:F}
			F(x,y)=\cos x+\cos y+\sin x\sin y(1+\cos x\cos y),\quad
			G=\frac{\partial^6 F}{\partial\bar\zeta^{4}\partial\zeta^{2}}.
		\end{equation}
		Then
		\begin{equation}\label{eq:ray}
			G(\R^2)\cap(-i[0,\infty))=\varnothing,\quad \inf_{\R^2}\abs G>0.
		\end{equation}
	\end{lemma}
	\begin{proof}
		Applying the Laplacian to the function $F$, denote $H=\Delta^2 F$, a direct computation gives
		\[
		H(x,y)=\cos x+\cos y+4\sin x\sin y+16\sin(2x)\sin(2y)
		\]
		and
		\[
		64G=(\partial_x+i\partial_y)^2 H=H_{xx}-H_{yy}+2iH_{xy},
		\]
		with $H_{xx}-H_{yy}=\cos y-\cos x$, $\mathrm{Im}(G)=H_{xy}/32,$. When $\Rea G=0$, we have $\cos x=\cos y=:s$, thus
		\[
		H_{xy}=4\cos x\cos y+64\cos(2x)\cos(2y)=4s^2+64(2s^2-1)^2>0.
		\]
		Hence $G$ never takes values in $-i[0,\infty)$,  the positive lower bound follows by $2\pi\Z^2$-periodicity and continuity.
	\end{proof}
	
	For each integer $N\ge 1$, set
	\begin{align}
		E_N(t)&=(1+it/N^2)^{N^3},\notag\\
		C_N(t)&=\Rea E_N(t),\quad S_N(t)=\Ima E_N(t),\notag\\
		F_N(x,y)&=C_N(x)+C_N(y)+S_N(x)S_N(y)\bigl(1+C_N(x)C_N(y)\bigr),\notag\\
		\varphi_N(x,y,z)&=\varphi_0(x,y,z)+N^{-5}F_N(x,y).\label{eq:phiN}
	\end{align}
	The functions $S_N$ and $C_N$ are analogues of the sine and cosine functions, respectively. $\varphi_N\in\R[x,y,z]$ is a real polynomial with rational coefficients.
	
	\begin{lemma}\label{lem:poly}
		For every sufficiently large integer $N$, the polynomial $\varphi_N$ in \eqref{eq:phiN} satisfies $K^4 L^2\varphi_N\ne 0$ everywhere on $S^2$.
	\end{lemma}
	\begin{proof}
		This proof requires no derivatives of order higher than six, 
		for $0\le j\le 6$, differentiating $E_N(t)=(1+it/N^2)^{N^3}$ gives
		\[
		E_N^{(j)}(t)
		=(iN)^j\prod_{\ell=0}^{j-1}\!\left(1-\frac{\ell}{N^3}\right)(1+it/N^2)^{N^3-j}.
		\]
		We start with uniform derivative estimates on compact intervals $I\subset\R$. 
		Noticing that when $N$ is large, $\prod_{\ell=0}^{j-1}\!\left(1-\frac{\ell}{N^3}\right)$ is $1+O(N^{-3})$, and expanding the logarithm uniformly for $t\in I$ gives
		\[
		(N^3-j)\log(1+it/N^2)
		=(N^3-j)\!\left(\frac{it}{N^2}+\frac{t^2}{2N^4}+O(N^{-6})\right)
		=iNt+O(N^{-1}),
		\]
		then $(1+it/N^2)^{N^3-j}=e^{iNt}(1+O(N^{-1}))$. Since $\abs{e^{iNt}}=1$ on $\R$, we obtain
		\[
		E_N^{(j)}(t)=(iN)^j e^{iNt}+O(N^{j-1}),\quad 0\le j\le 6,
		\]
		uniformly on $I$. Taking real and imaginary parts yields
		\[
		C_N^{(j)}(t)=N^j\cos(Nt+\frac{j\pi}{2})+O(N^{j-1}),\quad
		S_N^{(j)}(t)=N^j\sin(Nt+\frac{j\pi}{2})+O(N^{j-1}).
		\]
		Denote $H(t)=\sin(t)\cdot\cos(t)$, a direct differentiation shows that  the higher-order derivatives of $C_NS_N$ can be expressed as linear combinations of products of the two expressions above, and we have
		\[\frac{\partial^{k}}{\partial t^{k}}\bigl( C_N(t)S_N(t)\bigl)=N^{k}H^{(k)} (Nt) + O(N^{k-1}), \quad 0 \le k\le 6\]
		and the same estimate holds for $F_N(x,y)$ by differentiating term by term, we deduce that
		\begin{equation}\label{eq:4-2}
			\partial^\alpha F_N(x,y)=N^{\abs\alpha}(\partial^\alpha F)(Nx,Ny)+O(N^{\abs\alpha-1}),\quad \abs\alpha\le 6,
		\end{equation}
		uniformly on compact subsets of $\R^2$, here $ F$ is the seed function taked from Lemma ~\ref{lem:seed} .
		
		Next, we calculate the  terms of $K^4 L^2$ acting on a smooth function $f(x,y)$ independent of $z$. From \eqref{eq:LK_zeta} , $L=2z\partial_\zeta-\bar\zeta\partial_z$,
		\[
		L^2 f=4z^2\frac{\partial^2 f}{\partial\zeta^2}-2\bar\zeta\frac{\partial f}{\partial\zeta}.
		\]
		For any smooth function $g(x,y)$ independent of $z$, repeated application of $K=2z\partial_{\bar\zeta}-\zeta\partial_z$ yields
		\begin{align*}
			Kg&=2z\frac{\partial g}{\partial\bar\zeta},\\
			K^2 g&=4z^2\frac{\partial^2 g}{\partial\bar\zeta^2}-2\zeta\frac{\partial g}{\partial\bar\zeta},\\
			K^3 g&=8z^3\frac{\partial^3 g}{\partial\bar\zeta^3}-12\zeta z\frac{\partial^2 g}{\partial\bar\zeta^2},\\
			K^4 g&=16z^4\frac{\partial^4 g}{\partial\bar\zeta^4}-48\zeta z^2\frac{\partial^3 g}{\partial\bar\zeta^3}+12\zeta^2\frac{\partial^2 g}{\partial\bar\zeta^2}.
		\end{align*}
		Since $K(4z^2)=-8\zeta z$, $K^2(4z^2)=8\zeta^2$, and $K^3(4z^2)=0$, the Leibniz rule gives
		\begin{align*}
			K^4\!\left(4z^2\frac{\partial^2 f}{\partial\zeta^2}\right)
			&=4z^2 K^4\!\left(\frac{\partial^2 f}{\partial\zeta^2}\right)
			-32\zeta z K^3\!\left(\frac{\partial^2 f}{\partial\zeta^2}\right)
			+48\zeta^2 K^2\!\left(\frac{\partial^2 f}{\partial\zeta^2}\right)\\
			&=64z^6\frac{\partial^6 f}{\partial\zeta^2\partial\bar\zeta^4}
			-448\zeta z^4\frac{\partial^5 f}{\partial\zeta^2\partial\bar\zeta^3}+R_4' f,
		\end{align*}
		where $R_4'$ is a differential operator of order at most four with polynomial coefficients in $(x,y,z)$. Likewise, the sole fifth-order term in $-2K^4\!\left(\bar\zeta\frac{\partial f}{\partial\zeta}\right)$ is $-32\bar\zeta z^4\frac{\partial^5 f}{\partial\zeta\partial\bar\zeta^4}$. Collecting those higher-order terms, we obtain
		\[
		K^4 L^2 f
		=64z^6\frac{\partial^6 f}{\partial\zeta^2\partial\bar\zeta^4}
		-448\zeta z^4\frac{\partial^5 f}{\partial\zeta^2\partial\bar\zeta^3}
		-32\bar\zeta z^4\frac{\partial^5 f}{\partial\zeta\partial\bar\zeta^4}
		+R_4 f,
		\]
		where differential operator $R_4$ of order at most four with polynomial coefficients in $(x,y,z)$.
		Applying this fomula to $f=F_N$ and multiplying by $N^{-5}$, combinating \eqref{eq:4-2}, the six-order term contributes $64Nz^6 G(Nx,Ny)+O(z^6)$, the fifth-order terms contribute $O(z^4)$, and $N^{-5}R_4 F_N=O(N^{-1})$. Since $\abs z\le 1$ on $S^2$, it follows that
		\begin{equation}\label{eq:asympt}
			K^4 L^2\varphi_N=K^4 L^2\varphi_0+64Nz^6 G(Nx,Ny)+O(z^4+N^{-1})
		\end{equation}
		uniformly on $S^2$.
		
		Suppose that there exist $N_j\to\infty$ and $q_j=(x_j,y_j,z_j)\in S^2$ with $(K^4 L^2\varphi_{N_j})(q_j)=0$.  As \eqref{eq:ray}, we have $g_*=\inf_{\R^2}\abs G>0$. By \eqref{eq:asympt}, there is a constant $C_*>0$ independent of $j$ such that
		\[
		64g_* N_j z_j^6\le \max_{S^2}\abs{K^4 L^2\varphi_0}+C_*\bigl(z_j^4+N_j^{-1}\bigr).
		\]
		The right-hand side is uniformly bounded, so $N_j z_j^6$ is bounded and hence $z_j\to 0$. By the compactness of $S^2$, passing to a subsequence, we may assume that $q_j\to q_*=(x_*,y_*,z_*)\in S^2$, that $64N_j z_j^6\to\lambda\ge 0$, and that $(N_j x_j,N_j y_j)$ converges modulo $2\pi\Z^2$ to some $\theta\in\R^2/(2\pi\Z)^2$. Then $z_*=0$, so $(K^4 L^2\varphi_0)(q_*)=144i$ by Lemma~\ref{lem:equator}, while the error term in \eqref{eq:asympt} tends to zero. Taking the limit in \eqref{eq:asympt} and using the periodicity and continuity of $G$, we find
		\[
		0=144i+\lambda G(\theta).
		\]
		Clearly $\lambda\ne 0$, which forces $G(\theta)=-144i/\lambda\in -i[0,\infty)$, contradicting \eqref{eq:ray}. Hence $K^4 L^2\varphi_N$ is nowhere zero on $S^2$ for all sufficiently large $N$.
	\end{proof}
	The hypotheses of Theorem~\ref{thm:criterion} are now satisfied, which completes the proof of Theorem~\ref{thm:main}.

\end{document}